\documentclass[11pt]{article}
\usepackage{amsmath,amssymb,amsthm}
\usepackage[margin=27mm]{geometry}
\usepackage[hidelinks]{hyperref}
\hypersetup{pdftitle={Pentagon supersaturation in linear triple systems}}
\newtheorem{theorem}{Theorem}
\newtheorem{lemma}[theorem]{Lemma}
\newtheorem{proposition}[theorem]{Proposition}
\newtheorem{corollary}[theorem]{Corollary}
\title{Pentagon supersaturation beyond the Mubayi–Solymosi bound \thanks{ E-mail: 1519036064@qq.com (L. Zhang), qliu@fzu.edu.cn (Q. Liu), guobuze3@gmail.com, hujinze@fzu.edu.cn (J. Hu), menghanma664@163.com (M.~Ma), yhong@fzu.edu.cn (Y. Hong)
}}
\author{Liping Zhang$^{a}$, Qinghai Liu$^{a,c}$\footnote{Corresponding author.}, Buze Guo$^{b}$,    Jinze Hu$^{a}$, Menghan Ma$^{a}$, Yanmei Hong$^{b,c}$
	\\[1mm]
	{\small \it
		$^a$Center for Discrete Mathematics, Fuzhou University, Fuzhou, Fujian, 350108 China}\\
	{\small \it
		$^b$School of Mathematics and Statistics, Fuzhou University, Fuzhou, Fujian, 350108 China}\\
	{\small \it
		$^c$Key Laboratory for Operations Research and Cybernetics of Fujian Universities}
}
\date{}
\begin{document}
	\maketitle
	\begin{abstract}
		Let $F(n,m)$ be the minimum number of loose pentagons in an $n$-vertex linear triple system with $m$ edges. Mubayi and Solymosi proved that $F(n,m)\ge m^6/n^7$ when $m>100n^{3/2}$ and conjectured that this bound has the correct order in an intermediate density range. We show that $F(n,m)=\omega(m^6/n^7)$ whenever $n^{3/2}\ll m\ll n^2$, where  $a\ll b$ means $a/b\to0$ for $n\to \infty$. This disproves their conjectured order in this asymptotic subrange. Our proof uses auxiliary graphs associated with vertices and a finite partition argument. We also give an upper construction based on generalized hexagons. Writing $R=n^2/m$, it gives $F(n,m)\le C(m/n)^5R^{-3/5}\exp(C\sqrt{\log R})$ for $n^{3/2}\le m\le n^2/100$.
	\end{abstract}
	
	\section{Introduction}
	
	A triple system is a $3$-uniform hypergraph. It is \emph{linear} if any two distinct edges meet in at most one vertex. A \emph{loose pentagon} consists of five edges $\{v_i,v_{i+1},w_i\}$, where indices are taken modulo five and the ten vertices $v_1,\ldots,v_5,w_1,\ldots,w_5$ are distinct. For a triple system $H$, let $N_5(H)$ be the number of loose pentagons in $H$. We count copies by their edge sets and do not require them to be induced.
	
	For integers $n,m$ for which an $n$-vertex linear triple system
	with exactly $m$ edges exists, let $F(n,m)$ be the minimum of
	$N_5(H)$ over all such systems.  The maximum number of edges in a linear triple system with no loose pentagon is $\Theta(n^{3/2})$, see Ergemlidze, Gy\H{o}ri and Methuku~\cite{EGM} and the references therein. Jiang and Yepremyan~\cite{JY} studied supersaturation of even linear cycles. They also raised the stronger question of whether a lower bound of order $(m/n)^5$ holds for loose pentagons.  
	Mubayi and Solymosi~\cite{MS}
	proved that $F(n,m)\ge m^6/n^7$ for $n>10$ and
	$m>100n^{3/2}$. They conjectured~
	that this lower bound has the correct order when $C_1n^{3/2}\le m\le C_2n^2$ for a sufficiently large constant $C_1$ and a sufficiently small constant $C_2$.
	Our first result shows that the conjectured
	order fails even in the asymptotic range
	$n^{3/2}\ll m\ll n^2$.	
	\begin{theorem}\label{thm:lower}
		For every sequence of integers $n\to\infty$ and $m=m(n)$ satisfying $n^{3/2}\ll m\ll n^2$,
		\[
		\frac{F(n,m)}{m^6/n^7}\longrightarrow\infty.
		\]
	\end{theorem}
	
	The family defining $F(n,m)$ is nonempty in this range for all sufficiently large $n$. Indeed, take three classes of size $s=\lfloor n/3\rfloor$ and all triples $\{(1,i),(2,j),(3,i+j)\}$ with $i,j\in\mathbb Z/s\mathbb Z$. The resulting linear system has $s^2$ edges. Since $m=o(n^2)$, we can delete edges until exactly $m$ remain and add isolated vertices.

	
	Our second result gives an upper construction. Its range includes the sequences in Theorem~\ref{thm:lower} for all sufficiently large $n$.
	
	\begin{theorem}\label{thm:upper}
		There is a constant $C>0$ such that, for every sufficiently large integer $n$ and every integer $n^{3/2}\le m\le n^2/100$, there exists an $n$-vertex linear triple system $H$ with exactly $m$ edges and
		\[
		N_5(H)\le C\left(\frac mn\right)^5
		R^{-3/5}\exp\bigl(C\sqrt{\log R}\bigr),
		\qquad R=\frac{n^2}{m}.
		\]
	\end{theorem}
	
	A gap remains between the bounds in Theorems~\ref{thm:lower} and~\ref{thm:upper}. For example, if $m=\lfloor n^{8/5}\rfloor$, then $F(n,m)/n^{13/5}\to\infty$, while $F(n,m)\le n^{69/25+o(1)}$. The lower bound does not specify the rate of divergence or provide a fixed power improvement. In particular, we do not determine the order of $F(n,m)$.
	
	We outline the proofs. The proof of Theorem~\ref{thm:lower}, given in
	Section~\ref{sec:lower}, uses auxiliary graphs in the spirit of
	Mubayi and Solymosi~\cite{MS}. A hypothetical counterexample yields
	uniformly integrable two-step kernels and
	a vanishing normalized count of closed five-step walks after degree trimming. A finite
	partition argument based on Frieze--Kannan weak
	regularity~\cite{FK} shows that the triangle decomposition of the
	shadow rules this out.
	
	For Theorem~\ref{thm:upper}, we replace each line of a generalized
	hexagon with a linear triple system obtained from a progression-free
	set, and then take a Latin square blowup. Related substitution
	constructions appear in~\cite{KMV,Parvatov}. Section~\ref{sec:construction}
	gives the construction and the required closed-walk count.

	\medskip
	\noindent\emph{Notation.}
	For a graph or hypergraph $J$, write $v(J)=|V(J)|$ and $e(J)=|E(J)|$.
	For a graph $G$, let $N_G(x)$ and $\deg_G(x)$ denote the neighborhood and
	degree of $x$, and let $\Delta(G)$ be the maximum degree. A
	\emph{directed edge} is an ordered pair $(x,y)$ with $xy\in E(G)$.
	The set $\vec E(G)$ contains both $(x,y)$ and $(y,x)$ for each edge $xy$. The shadow $\partial H$
	of a triple system $H$ is the graph on $V(H)$ in which two vertices are
	adjacent if they lie in a common edge of $H$.
	Let $P_k$ and $C_k$ denote the path and cycle on $k$ vertices, respectively.
	
	A \emph{walk of length $\ell$} in $G$ is an ordered sequence
	$(x_0,\ldots,x_\ell)$ with $x_ix_{i+1}\in E(G)$ for $0\le i<\ell$.
	Vertices and edges may be repeated. The walk is \emph{closed} if
	$x_\ell=x_0$. We count walks with their starting position and
	direction of traversal specified.
	
	Let $\operatorname{hom}(F,G)$ denote the number of graph homomorphisms from $F$
	to $G$. Thus $\operatorname{hom}(P_k,G)$ counts ordered walks of length
	$k-1$, and $\operatorname{hom}(C_k,G)$ counts ordered closed walks of length
	$k$. We use $[k]=\{1,\ldots,k\}$ and
	$\mathbf1_A$ for the indicator of $A$. Unless stated otherwise,
	$\mathbb E_x$ denotes averaging over a uniformly chosen vertex of the
	current graph, and distinct averaging variables are chosen independently.

	\section{Proof of the lower bound}\label{sec:lower}
	
	\subsection{Rooted auxiliary graphs and consequences}\label{sec:root}
	
	We first introduce an auxiliary graph for each vertex. We then use them to study a hypothetical counterexample to Theorem~\ref{thm:lower}.
	
	Let $H$ be a linear triple system with $n$ vertices and $m$ edges. Let $G=\partial H$. The edges of $G$ are partitioned into the triangles  from the edges of $H$. We refer to these as the triangles of the decomposition. For $xy\in E(G)$, let $f(x,y)$ be the third vertex of the triangle of the decomposition containing $xy$. For each vertex $x$, the triangles containing $x$ in this decomposition pair up the vertices of $N_G(x)$: each $y$ is paired with $f(x,y)$. Thus $f(x,f(x,y))=y$ and $f(x,y)\ne y$. Let $d=6m/n$ be the average degree of $G$, and let $\alpha=d^2/n$.
	For $v,x\in V(G)$, let $b(v,x)=|N_G(v)\cap N_G(x)|$. Here we allow $v=x$. For each $v$, define a graph $F_v$ on $V(G)$ with edge set $\{xy\in E(G): f(x,y)\in N_G(v)\}$.
	The pairing at $x$ maps $N_{F_v}(x)$ bijectively to $N_G(x)\cap N_G(v)$. Hence $\deg_{F_v}(x)=b(v,x)$ for every $x$, including $x=v$.
	
	Delete $v$ from $F_v$, and then repeatedly delete vertices of current degree less than $64$. Let $K_v$ be the resulting graph. Let $k(v,x)=\deg_{K_v}(x)$ if $x\in V(K_v)$, and $k(v,x)=0$ otherwise. A nonempty $K_v$ has minimum degree at least $64$. Deleting $v$ removes $\deg_G(v)$ edges, and the subsequent deletions remove at most $64n$ edges. It follows that
	\begin{equation}\label{eq:prune}
	0\le k(v,x)\le b(v,x),\qquad
	\sum_{v,x}\bigl(b(v,x)-k(v,x)\bigr)\le 2nd+128n^2.
	\end{equation}
	
	\begin{lemma}\label{lem:root-path}
		We have
		\begin{equation}\label{eq:path}
		\sum_{v\in V(G)}\operatorname{hom}(P_4,K_v)\le40N_5(H).
		\end{equation}
	\end{lemma}
	
	\begin{proof}
		Fix $v$ and a directed edge $(x,y)$ of $K_v$.  Since $v\notin V(K_v)$ and $f(x,y)\in N_G(v)$, the vertices $v,x,y,f(x,y)$ are distinct.
		
		Choose $w\in N_{K_v}(x)$, and let $a=f(w,x)$ and $a'=f(v,a)$. The vertex $a'$ is defined because $wx\in E(F_v)$ implies $a\in N_G(v)$. For each fixed vertex, the pairing defined by $f$ is a bijection of its neighborhood. Hence the maps $w\mapsto a$ and $w\mapsto a'$ are injective, as is $w\mapsto w$. The vertices $w,a,a'$ are distinct. Indeed, $w\ne a$ and $a\ne a'$ by the definition of $f$. If $w=a'$, then the distinct hyperedges $\{w,a,x\}$ and $\{w,a,v\}$ share the pair $\{w,a\}$, contrary to linearity. Each of the three injective maps sends at most four choices of $w$ to $\{v,x,y,f(x,y)\}$. Thus at most $12$ choices of $w$ fail to avoid this set.
		
		Now fix an admissible $w$. Choose $z\in N_{K_v}(y)$, and let $c=f(y,z)$ and $c'=f(v,c)$. By the same argument, the maps $z\mapsto z,c,c'$ are injective and these three vertices are distinct. Requiring them to avoid the seven vertices $v,x,y,f(x,y),w,a,a'$ excludes at most $21$ choices of $z$. Every remaining pair $w,z$ gives the edges
		\[
		\{v,a,a'\},\quad \{a,x,w\},\quad \{x,y,f(x,y)\},\quad
		\{y,c,z\},\quad \{c,v,c'\}.
		\]
		The five intersection vertices (called core vertices below) are $(v,a,x,y,c)$, and their respective expansion vertices are $(a',w,f(x,y),z,c')$. Our exclusions ensure that these ten vertices are distinct. The five displayed edges therefore form a loose pentagon. Since $k(v,x),k(v,y)\ge64$, the number of admissible pairs is at least $(k(v,x)-12)(k(v,y)-21)\ge \frac14 k(v,x)k(v,y)$.
		The ordered core sequence $(v,a,x,y,c)$ determines $w=f(a,x)$ and $z=f(y,c)$. It also determines the other expansion vertices. Conversely, the edge set of a loose pentagon determines its five core vertices, they are the vertices contained in two of its edges. Their cyclic order is determined up to the choice of a starting vertex and a direction. Thus each unlabelled pentagon gives at most ten ordered core sequences. Summing over $v$ and the directed middle edges $(x,y)$ proves \eqref{eq:path}, since $\operatorname{hom}(P_4,K_v)=\sum_{(x,y)\in\vec E(K_v)}k(v,x)k(v,y)$.
	\end{proof}
	
	A function $q$ on $V(G)^2$ is \emph{integrable} if
	$|V(G)|^{-2}\sum_{v,x}|q(v,x)|<\infty$. This holds for every finite-valued
	function on a finite graph. A sequence $(q_j)$ of nonnegative functions
	on $V(G_j)^2$ is \emph{uniformly integrable} if
	\begin{equation}\label{eq:ui}
	\lim_{M\to\infty}\sup_j\mathbb E_{v,x}
	[q_j(v,x)\mathbf1_{\{q_j(v,x)>M\}}]=0.
	\end{equation}
	Thus the contribution from values larger than $M$ tends to zero uniformly
	over the sequence. The vertex sets may change with $j$.
	
	For an $n$-vertex graph $G$ with  average degree $d>0$,
	define its normalized two-step function, also called its normalized
	common-neighbor function, by
	\[
	Q(x,z)=\frac n{d^2}|N_G(x)\cap N_G(z)|.
	\]
	\begin{lemma}\label{lem:uniform-trimming}
		Let $(H_j)$ be a sequence of linear triple systems. Let $G_j=\partial H_j$,
		$n_j=v(H_j)$, and $d_j=6e(H_j)/n_j>0$. Suppose that $n_j\to\infty$ and
		for a fixed $C>0$,
		\begin{equation}\label{eq:counterassumption}
		d_j/\sqrt{n_j}\to\infty,\qquad d_j/n_j\to0,\qquad
		N_5(H_j)\le Cd_j^6/n_j.
		\end{equation}
		Then the functions $Q_j(v,x)$
		are uniformly integrable. Moreover, there are a fixed $L>0$ and
		subhypergraphs $H'_j\subseteq H_j$ on the same vertex sets such that
		$e(H'_j)\ge e(H_j)/2$. Writing $G'_j=\partial H'_j$ and
		$d'_j=6e(H'_j)/n_j$, we have $d_j/2\le d'_j\le d_j$,
		$\Delta(G'_j)\le Ld'_j$, and $N_5(H'_j)\le64C(d'_j)^6/n_j$.
		The functions $Q'_j(v,x)$
		are also uniformly integrable.
	\end{lemma}
	
	\begin{proof}
		Let $Q(v,x)=b(v,x)/\alpha$. We first prove uniform integrability.
		For a graph $F$ on at most $n$ vertices, let $a_x=\deg_F(x)$. By Cauchy--Schwarz,
		\begin{align*}
		\left(\sum_xa_x^{3/2}\right)^2
		&=\left(\sum_{(x,y)\in\vec E(F)}\sqrt{a_xa_y}\,a_y^{-1/2}\right)^2\\
		&\le\left(\sum_{(x,y)\in\vec E(F)}a_xa_y\right)
		\left(\sum_{(x,y)\in\vec E(F)}a_y^{-1}\right)
		\le n\operatorname{hom}(P_4,F).
		\end{align*}
		The second sum is the number of nonisolated vertices of $F$. Apply this inequality to each $K_v$, sum over $v$, and use Lemma~\ref{lem:root-path}. Another application of Cauchy--Schwarz gives
		\begin{equation}\label{eq:k-moment}
		\mathbb E_{v,x}\left[\left(\frac{k(v,x)}{\alpha}\right)^{3/2}\right]
		\le\sqrt{\frac{40nN_5(H)}{d^6}}=O(1).
		\end{equation}
		By \eqref{eq:prune} and $n^2\alpha=nd^2$,
		\begin{equation}\label{eq:L1-error}
		\mathbb E_{v,x}\left|Q(v,x)-\frac{k(v,x)}{\alpha}\right|
		\le \frac2d+\frac{128n}{d^2}=o(1).
		\end{equation}
		For every $M>0$, we have
		$
		Q\mathbf1_{\{Q>2M\}}\le2|Q-k/\alpha|+2(k/\alpha)\mathbf1_{\{k/\alpha>M\}}.
		$
		The expectation of the second term is $O(M^{-1/2})$ by \eqref{eq:k-moment}. By \eqref{eq:L1-error}, for any $\varepsilon>0$ we may first choose a tail of the sequence on which the first expectation is at most $\varepsilon$. Then choose $M$ large enough to bound the second expectation by $\varepsilon$ and to control the finitely many initial systems. This proves \eqref{eq:ui}.
		
		We next remove edges incident with vertices of large degree. The identity $\sum_{v,x}b(v,x)=\sum_x\deg_G(x)^2$ and \eqref{eq:ui} give $\sum_x\deg_G(x)^2\le C_1nd^2$ for a fixed $C_1$. Choose a fixed $L_0\ge6C_1$, and delete every edge of $H$ containing a vertex $x$ with $\deg_G(x)>L_0d$. Write $H'$ for the remaining hypergraph. The degree of $x$ in $H$ is $\deg_G(x)/2$. Hence the number of deleted edges is at most
		\[
		\tfrac12\sum_{\deg_G(x)>L_0d}\deg_G(x)
		\le\frac{1}{2L_0d}\sum_x\deg_G(x)^2
		\le\frac{C_1nd}{2L_0}\le\frac m2.
		\]

		The new average shadow degree $d'$ satisfies $d/2\le d'\le d$, and the new maximum shadow degree is at most $L_0d\le2L_0d'$. Moreover, $N_5(H')\le N_5(H)\le64C(d')^6/n$. Thus the new sequence satisfies \eqref{eq:counterassumption} with $C$ replaced by $64C$. We may therefore apply the preceding uniform integrability argument again to the new sequence. This proves uniform integrability for the new normalized  two-step
		functions and completes the proof with $L=2L_0$.
	\end{proof}

	\begin{lemma}\label{lem:closed-walks}
		Let $H$ be a linear triple system on $n$ vertices and let $G=\partial H$.
		Then
		\begin{equation}
		\operatorname{hom}(C_5,G)=10N_5(H)+O(n(\Delta(G))^3).
		\end{equation}
		
	\end{lemma}
	
	\begin{proof}	Let $\Delta=\Delta(G)$.
		If the five core vertices of a closed walk are distinct, then linearity uniquely determines the third vertex completing each of its edges. If these five  vertices are also distinct and avoid the core, the corresponding edges form a loose pentagon. Every such pentagon gives exactly ten ordered closed walks, according to the starting core vertex and direction. We bound the remaining walks by considering three types. In each type, there are only constantly many choices of the positions involved.
		
		First, suppose that a core vertex is repeated. The image of the walk is a connected graph on at most four vertices. There are only constantly many possible identifications of the five positions. Choose one image vertex in $n$ ways. Then choose the remaining vertices along a spanning tree, with at most $\Delta$ choices at each step. This gives $O(n\Delta^3)$ walks.
		
		Second, suppose that the core vertices are distinct but a completing vertex is a core vertex. Fix the position of the corresponding core edge and the position of its completing vertex. Choose the directed core edge in at most $n\Delta$ ways, its completing vertex is then determined. Choose the two remaining core vertices successively, each as a neighbor of a vertex already chosen along the five-cycle. There are at most $\Delta^2$ such choices, and we retain only choices that complete the walk. Hence this type also contributes $O(n\Delta^3)$ walks.
		
		Third, suppose that the core vertices are distinct, all completing vertices avoid the core, and two completing vertices repeat. The corresponding core edges are nonadjacent. Otherwise their hyperedges both contain their common core vertex and the common completing vertex. By linearity, these hyperedges would be equal, contradicting the distinctness of the three core vertices and the fact that the completing vertex lies outside the core. Choose the common completing vertex in $n$ ways. There are at most $\Delta/2$ hyperedges contain it, so the two corresponding hyperedges have $O(\Delta^2)$ choices. Each gives two core vertices. The fifth core vertex is adjacent to one of these four vertices, and thus has at most $\Delta$ choices. There are only constantly many ways to assign these vertices to the five positions. Therefore this type contributes $O(n\Delta^3)$ walks as well.
		The three bounds prove the Lemma. 
	\end{proof}
	If Theorem~\ref{thm:lower} fails, pass to a sequence satisfying
	\eqref{eq:counterassumption} and apply Lemma~\ref{lem:uniform-trimming}.
	Rename the resulting systems and their parameters as $H,G,d,Q$.
	After enlarging $C$, \eqref{eq:counterassumption} still holds, the functions
	$Q$ are uniformly integrable, and $\Delta(G)\le Ld$ for a fixed $L$.
	By Lemma \ref{lem:uniform-trimming} and  Lemma \ref{lem:closed-walks}, 
	we have the following Corollary.
	\begin{corollary}
		Suppose that
		$(H_j)$ is a sequence of linear triple systems, with $n_j=v(H_j)$,
		shadows $G_j=\partial H_j$ of positive average degree $d_j$, and
		fixed constants $C,L>0$ such that
		$d_j/\sqrt{n_j}\to\infty$, $d_j/n_j\to0$,
		$N_5(H_j)\le Cd_j^6/n_j$, and $\Delta(G_j)\le Ld_j$.
		Then $\operatorname{hom}(C_5,G_j)/d_j^5\to0$.	
	\end{corollary}
	\subsection{Triangle decompositions and closed walks}\label{sec:walks}
	
	We now prove the graph counting result needed to complete the proof of Theorem~\ref{thm:lower}. Let $G$ be an $n$-vertex graph with average degree $d>0$ whose edges are partitioned into triangles. Use the third-vertex map $f$ associated with this decomposition, as in Section~\ref{sec:root}. Let $\lambda$ assign mass $1/n$ to each vertex of $G$. Thus $\lambda(S)=|S|/n$ for $S\subseteq V(G)$, and $\lambda^2$ assigns mass $1/n^2$ to each ordered pair of vertices. Assign mass $1/(nd)$ to each directed edge, and denote the resulting probability measure by $\mu$. 
	
	Its density with respect to $\lambda^2$ is $W(x,y)=(n/d)\mathbf1_{\{xy\in E(G)\}}$. The function $Q$ introduced above satisfies
	\[
	Q(x,z)=\mathbb E_y[W(x,y)W(y,z)].
	\]
	
	\begin{proposition}\label{prop:walk}
		Let $(G_j)$ be a sequence of graphs with average degrees $d_j>0$  whose edges are partitioned into triangles. Suppose that $\Delta(G_j)\le Ld_j$ for a fixed $L$ and that the associated functions $Q_j$ are uniformly integrable. Then
		\[
		\liminf_{j\to\infty}\frac{\operatorname{hom}(C_5,G_j)}{d_j^5}>0.
		\]
	\end{proposition}
	
	We will use the following partition lemma. Its proof is given in the appendix. The measures
	$\lambda_j,\mu_j$ and the functions $W_j,Q_j$ are defined from $G_j$ as above.
	
	\begin{lemma}\label{lem:partition}
		Let $(G_j)$ be a sequence of graphs with positive average degrees, and suppose
		that the associated functions $Q_j$ are uniformly integrable. For each $j$ and
		$z\in V(G_j)$, let $S_z\subseteq V(G_j)$. Suppose that $\mathbb E_{z\in V(G_j)}\mu_j(S_z\times S_z)\to0$ as $j\to\infty$.
		Fix $0<\eta<1$. For each $j$, there is an exceptional set
		$Z_0\subseteq V(G_j)$, a partition of $V(G_j)\setminus Z_0$ into classes $T$,
		and an associated set $D_T\subseteq V(G_j)$ for each class such that
		\begin{align}
		\lambda_j(Z_0)&\le\eta,\label{eq:partition-exception}\\
		\sum_T\mathbb E_z[\mathbf1_T(z)\lambda_j(S_z\setminus D_T)]
		&\le2\eta,\label{eq:partition-loss}\\
		\sum_T\mu_j(D_T\times D_T)&\le12\eta+o(1).\label{eq:partition-edges}
		\end{align}
	\end{lemma}
	
	\begin{proof}[Proof of Proposition~\ref{prop:walk}]
		Suppose for a contradiction that the conclusion fails. By passing to a subsequence, we may assume that $\operatorname{hom}(C_5,G_j)/d^5\to0$. We ignore the index of the subscript $j$. Let $S_z=\{u:Q(u,z)\ge 1/16\}$. By expanding $Q$ and using the symmetry of $W$,
		\begin{align*}
		\mathbb E_{u,v,z}[W(u,v)Q(u,z)Q(v,z)]
		&=\mathbb E_{u,v,z,x,y}[W(u,v)W(u,x)W(x,z)\cdot W(v,y)W(y,z)] \\
		&=\operatorname{hom}(C_5,G)/d^5.
		\end{align*}
		The second line is the number of closed walks $z,x,u,v,y,z$ divided by $d^5$. Consequently,
		\begin{equation}\label{eq:walk-sparse}
		\tfrac1{256}\mathbb E_z\mu(S_z\times S_z)\le \operatorname{hom}(C_5,G)/d^5\longrightarrow0.
		\end{equation}
		Fix $0<\eta<1$. By \eqref{eq:walk-sparse}, Lemma~\ref{lem:partition} applies to the sets $S_z$. We obtain $Z_0$, the classes $T$, and their sets $D_T$.
		
		We now define a finite measure $\Gamma$ on $V(G)^3$. For each triangle of the decomposition, each ordering $(u,v,x)$ of its vertices, and each neighbor $z$ of $x$, add mass $1/(nd^2)$ at $(u,v,z)$. Let $\Gamma_{uz},\Gamma_{vz},\Gamma_{uv}$ and $\Gamma_z$ denote its
		marginals. 
		They satisfy
		\begin{equation}\label{eq:gamma-marginals}
		\Gamma_{uz}=\Gamma_{vz}=Q\lambda^2,\qquad
		\Gamma_{uv}\le L\mu,\qquad \Gamma_z\le L^2\lambda.
		\end{equation}
		Indeed, for fixed $u,z$, the possible $x$ are their common neighbors, and each such $x$ uniquely determines $v=f(u,x)$. Thus $\Gamma_{uz}(\{(u,z)\})=|N_G(u)\cap N_G(z)|/(nd^2)=Q(u,z)/n^2$. By symmetry, the $vz$ marginal is the same. 
		
		For a fixed directed edge $uv$, the vertex $x=f(u,v)$ is determined and has at most $Ld$ neighbors $z$. This gives $\Gamma_{uv}\le L\mu$. Finally, for a fixed $z$ there are at most $\sum_{x\in N_G(z)}\deg_G(x)\le L^2d^2$ choices of $(u,v,x)$. This gives the asserted bound on $\Gamma_z$. Also,
		\begin{equation}\label{eq:gamma-total}
		\Gamma(V(G)^3)=\frac{\sum_x\deg_G(x)^2}{nd^2}\ge1.
		\end{equation}
		Note that $\Gamma$ need not be a probability measure.
		
		Uniform integrability gives a function $\omega(t)\to0$ as $t\to0$,
		independent of $j$, such that for every $j$ and every set
		$E\subseteq V(G_j)^2$ with $\lambda_j^2(E)\le t$, we have $\mathbb E_{u,z}[Q_j(u,z)\mathbf1_E(u,z)]\le\omega(t)$.
		Indeed, for every $M>0$, splitting the expectation according to
		whether $Q_j\le M$ or $Q_j>M$ gives the uniform upper bound
		$Mt+\sup_j\mathbb E[Q_j\mathbf1_{\{Q_j>M\}}]$.	 First choose $M$ large,
		then let $t$ be small.
		
		Let $\mathcal B$ be the set of triples $(u,v,z)$ for which $z$ belongs to a remained class $T$ and $u,v\in D_T$. We bound $\Gamma(\mathcal B)$ from below and above. By \eqref{eq:partition-exception}, the mass with $z\in Z_0$ is at most $L^2\eta$. Since $Q(u,z)<1/16$ when $u\notin S_z$, the mass with $u\notin S_z$ is at most $1/16$, and the same holds for $v$. 
		
		By \eqref{eq:partition-loss}, the set of pairs $(u,z)$ with $z$ in a remained class $T$ and $u\in S_z\setminus D_T$ has $\lambda^2$-measure at most $2\eta$. Its $\Gamma_{uz}$-mass is therefore at most $\omega(2\eta)$. The same bound holds with $v$ in place of $u$. Together with \eqref{eq:gamma-total}, these estimates yield
		\begin{equation}\label{eq:gamma-lower}
		\Gamma(\mathcal B)\ge\tfrac78-2\omega(2\eta)-L^2\eta.
		\end{equation}
		On the other hand, \eqref{eq:gamma-marginals} and \eqref{eq:partition-edges} give
		\begin{equation}\label{eq:gamma-upper}
		\Gamma(\mathcal B)\le L\sum_T\mu(D_T\times D_T)\le12L\eta+o(1).
		\end{equation}
		The sets $D_T$ need not be disjoint, but the sum gives an upper bound.
		Choose a sufficiently small $\eta>0$, independent of $j$, such that
		$2\omega(2\eta)+(L^2+12L)\eta<1/2$. With this $\eta$ fixed, the bounds \eqref{eq:gamma-lower} and \eqref{eq:gamma-upper} then give a contradiction.
	\end{proof}
	
	\begin{proof}[Proof of Theorem~\ref{thm:lower}]
		Suppose not, there are sequences $n_j\to\infty$ and $m_j$
		with $n_j^{3/2}\ll m_j\ll n_j^2$, a fixed constant $C>0$, and
		linear triple systems $H_j$ with $v(H_j)=n_j$, $e(H_j)=m_j$, and
		$N_5(H_j)\le Cm_j^6/n_j^7$. The average shadow degree is
		$d_j=6m_j/n_j$. After choosing $C$, these systems satisfy the
		hypotheses of Lemma~\ref{lem:uniform-trimming}.
		Let $H'_j$ and $G'_j$ be the resulting systems and shadows, and let
		$d'_j$ be the average degree of $G'_j$. Since $d_j/2\le d'_j\le d_j$,
		we have $d'_j/\sqrt{n_j}\to\infty$ and $d'_j/n_j\to0$.
		The remaining conclusions of Lemma~\ref{lem:uniform-trimming} allow
		us to apply Lemma~\ref{lem:closed-walks}, giving
		$\operatorname{hom}(C_5,G'_j)/(d'_j)^5\to0$.
		The edges of $G'_j$ are partitioned into the triangles  from
		the edges of $H'_j$. Its maximum degree is at most $Ld'_j$, and its
		normalized common-neighbor functions are uniformly integrable.
		Thus Proposition~\ref{prop:walk} gives a positive lower limit for the
		same ratio, a contradiction.
	\end{proof}

	\section{An upper bound from generalized hexagons}\label{sec:construction}
	
	We prove Theorem~\ref{thm:upper} by replacing each line of a generalized hexagon with a dense linear triple system and then taking a Latin square blowup. We begin with a consequence of Behrend's construction~\cite{Behrend}. There is a  constant $K$ such  for every sufficiently large integer $L$, there is a set $A\subseteq[L]$ with $|A|\ge L\exp(-K\sqrt{\log L})$ and $A$ contains no three distinct elements $a,b,c$ satisfying $a+c=2b$.

	\begin{lemma}\label{up:inner}
		There are  constants $c,K>0$ with the following property. For every sufficiently large integer $r$, there is a linear triple system $J_r$ on $r$ vertices with at least $cr^2\exp(-K\sqrt{\log r})$ edges such that every triangle of its shadow is the shadow of an edge of $J_r$.
	\end{lemma}
	
	\begin{proof}
		Let $L=\lfloor r/6\rfloor$, and choose an appropriate 
		set $A\subseteq[L]$ containing no three distinct elements in arithmetic progression.	
		Take three disjoint vertex classes indexed by $[L]$, $[2L]$, and $[3L]$. For each $x\in[L]$ and $a\in A$, add the edge $\{(1,x),(2,x+a),(3,x+2a)\}$. Add isolated vertices to obtain exactly $r$ vertices. Any two coordinates determine $x$ and $a$, so $J_r$ is linear. After choosing the constants, it has $L|A|\ge cr^2\exp(-K\sqrt{\log r})$ edges.
		
		First, $J_r$ has no loose triangle. Otherwise, the three pairwise intersection vertices lie in distinct vertex classes. Relabel the edges so that two of them have parameters $(x,a)$ and $(x,b)$ and meet in the first class. Let $(y,c)$ be the parameters of the third edge, and suppose it meets these two edges in the third and second classes, respectively. Then $y+2c=x+2a$ and $y+c=x+b$, so $b+c=2a$. Since $A$ is progression-free, $a=b=c$, and then $x=y$. The three edges are equal, a contradiction.
		
		Now consider a triangle in the shadow. If two of its graph edges come from one hyperedge, then so does the third. Otherwise, its graph edges come from three distinct hyperedges. By linearity, their third vertices are distinct and lie outside the triangle. These hyperedges therefore form a loose triangle, a contradiction. This proves the lemma.
	\end{proof}
	
	A Berge cycle of length $k\ge2$ in a hypergraph consists of distinct vertices $x_1,\ldots,x_k$ and distinct edges $e_1,\ldots,e_k$ such that $\{x_i,x_{i+1}\}\subseteq e_i$ for each $i$, where indices are taken modulo $k$. A hypergraph is linear if and only if it contains no Berge cycle of length two. The Berge girth is the length of a shortest Berge cycle.
	
	We next describe the geometric system in which we will place copies of $J_r$. For every prime power $q$, a classical generalized hexagon gives a $(q+1)$-uniform hypergraph $\mathcal D_q$ with Berge girth six. It has
	\[
	v_q=(q+1)(q^8+q^4+1)\quad\text{vertices and}\quad
	(q^3+1)(q^8+q^4+1)\quad\text{edges},
	\]
	and every vertex has degree $q^3+1$. In particular, $\mathcal D_q$ is linear and has no Berge cycle of length three, four, or five. For a background account of generalized polygons, see Thas~\cite{Thas}, the parameter values and this hypergraph form are recorded in Parvatov~\cite[Section~3]{Parvatov}. We use only the classical basic construction stated there.
	
	For every sufficiently large prime power $q$, replace each edge of $\mathcal D_q$ with a copy of $J_{q+1}$ on the same vertex set. Let $B_q$ be the resulting triple system on the same vertex set, so that $v(B_q)=v_q$, and let $G_q$ be its shadow. Distinct edges of $\mathcal D_q$ meet in at most one vertex. Hence $B_q$ is linear, and each edge of $G_q$ has a unique
	supporting edge of $\mathcal D_q$. We call the latter a \emph{line}.
	Thus the supporting line of $xy\in E(G_q)$ is the unique
	$(q+1)$-vertex edge of $\mathcal D_q$ containing both $x$ and $y$.
	It is the vertex set on which the copy of $J_{q+1}$ contributing $xy$
	was placed. The next lemma shows that the short cycles needed in our count lie in single lines.
	
	\begin{lemma}\label{up:local}
		Every triangle and every simple five-cycle of $G_q$ is contained in one line. Consequently, the triangles of $G_q$ are exactly the edges of $B_q$.
	\end{lemma}
	
	\begin{proof}
		Let $C$ be a simple cycle of length three or five. Label each edge of $C$ by its supporting line, and merge each maximal cyclic run with the same label into one segment.  If all labels are
		equal, then $C$ is contained in one line. Otherwise, partition $C$
		into maximal paths whose edges have the same label. Each path has
		two distinct endpoints in its supporting line, and consecutive
		paths have different labels.

		Suppose that a label appears more than once. Choose two of its occurrences. The numbers of segments strictly between them in the two cyclic directions sum to at most three, since there are at most five segments in total. Each number is positive because consecutive segment labels differ. Hence one of the two intervals contains exactly one segment. Its supporting line and the repeated line both contain its two distinct endpoints, contrary to the linearity of $\mathcal D_q$. Thus the segment labels are distinct.
		
		If two segments remain, their two distinct supporting lines contain both common endpoints, again contradicting linearity. If at least three segments remain, the segment endpoints and supporting lines form a Berge cycle of length at most five, contrary to the girth of $\mathcal D_q$. Therefore all the edges of $C$ have the same supporting line.
		
		By Lemma~\ref{up:inner}, every triangle contained in one line is the shadow of an edge of the copy of $J_{q+1}$ on that line. This proves the last assertion.
	\end{proof}
	
	We use the construction and the localization lemma to bound the number of edges and closed
	five-step walks in the base system.
	
	\begin{lemma}\label{up:base}
		For all sufficiently large prime powers $q$, the system $B_q$ satisfies
		\[
		q^9\le v_q\le Cq^9,
		\qquad e(B_q)\ge cq^{13}\exp(-K\sqrt{\log q}),
		\qquad \operatorname{tr}(A_q^5)\le Cq^{17},
		\]
		where $A_q$ is the adjacency matrix of $G_q$ and $c,C,K>0$ are  constants.
	\end{lemma}
	
	\begin{proof}
		The estimates for $v_q$ and $e(B_q)$ follow from the parameters of $\mathcal D_q$ and Lemma~\ref{up:inner}. Counting pairs within each line gives $e(B_q)=O(q^{13})$. Also, every vertex of $G_q$ lies on $q^3+1$ lines and has at most $q$ neighbors on each line. Thus $\Delta(G_q)=O(q^4)$.
		
		Write $N_{C_5}(G)$ for the number of simple five-cycles of a graph $G$. By Lemma~\ref{up:local}, every such cycle of $G_q$ lies in one line. There are $O(q^{11})$ lines, and hence $N_{C_5}(G_q)=O(q^{11}(q+1)^5)=O(q^{16})$.
		For any simple graph $G$ with adjacency matrix $A$,
		\[
		\operatorname{tr}(A^5)
		=10N_{C_5}(G)+10\!\sum_{\{u,v,w\}\text{ a triangle of }G}
		\bigl(\deg_G(u)+\deg_G(v)+\deg_G(w)-3\bigr).
		\]
		Indeed, a closed five-step walk either traverses a simple five-cycle or is supported on a triangle together with at most one incident edge. A triangle contributes $30$ walks supported on itself, and each incident edge leading outside it contributes ten walks. 
		
		By Lemma~\ref{up:local}, the number of triangles of $G_q$ is $e(B_q)=O(q^{13})$. The second term is thus $O(q^{13}\cdot q^4)=O(q^{17})$. Together with the bound on $N_{C_5}(G_q)$, this proves the trace estimate.
	\end{proof}
	
	We now define the Latin square blowup and bound its number of pentagons. Let $B$ be a linear triple system and $t\ge1$ an integer. Replace each vertex $u$ by the vertex class $\{(u,i):i\in\mathbb Z/t\mathbb Z\}$. For every edge $\{u,v,w\}$ of $B$, fix an ordering and include all triples $\{(u,i),(v,j),(w,i+j)\}$ with $i,j\in\mathbb Z/t\mathbb Z$. Denote the resulting system by $B(t)$. It is linear. Indeed, two vertices in different classes determine the corresponding edge of $B$, if one exists, and then determine the third vertex uniquely. Moreover, $v(B(t))=tv(B)$ and $e(B(t))=t^2e(B)$.
	
	\begin{lemma}\label{up:blowup}
		If $A$ is the adjacency matrix of the shadow of $B$, then $N_5(B(t))\le \frac{t^5}{10}\operatorname{tr}(A^5)$.
	\end{lemma}
	
	\begin{proof}
		Choose a starting intersection vertex and a direction on a loose pentagon of $B(t)$. Its five intersection vertices map to a closed walk of length five in the shadow of $B$. The mapped walk may repeat vertices. For each such walk, there are at most $t^5$ choices for the five vertices in their corresponding vertex classes. Each consecutive pair uniquely determines the hyperedge containing it and hence its third vertex. Some choices fail to give ten distinct vertices, discarding them only decreases the count. Each pentagon has exactly ten choices of the starting intersection vertex and direction.
	\end{proof}
	
	\begin{proof}[Proof of Theorem~\ref{thm:upper}]
		The stated range gives $100\le R\le\sqrt n$. Let $c,C,K>0$ be the constants in Lemma~\ref{up:base}, and let $c_1=c/(4C^2)$. Choose $\beta>0$ so that $5\beta>K/\sqrt5$, and then choose $c_0\in(0,1]$ so that $c_1c_0^{-5}\ge1$. Finally, choose a sufficiently large  constant $R_0$ so that whenever $R\ge R_0$, the quantity $q_*=c_0R^{1/5}\exp(-\beta\sqrt{\log R})$ is large enough to admit a power of two $q$ with $q_*/2<q\le q_*$ to which Lemma~\ref{up:base} applies. We first consider $R\ge R_0$.
		
		The choice of $q$ gives $v_q\le Cq^9\le Cc_0^9n^{9/10}$. For all sufficiently large $n$,  $v_q\le n/2$. Let $t=\lfloor n/v_q\rfloor$. Then $n/(2v_q)\le t\le n/v_q$. By Lemma~\ref{up:base} and the choice of $c_1$,
		$
		e(B_q(t))\ge c_1n^2q^{-5}\exp(-K\sqrt{\log q}).
		$
		Since $q\le q_*$ and $c_0\le1$, we have $\log q\le(\log R)/5$, and the right-hand side is at least
		\[
		c_1c_0^{-5}\frac{n^2}{R}
		\exp\!\left((5\beta-K/\sqrt5)\sqrt{\log R}\right).
		\]
		By the choices of $\beta$ and $c_0$, this is at least $m=n^2/R$. Thus $B_q(t)$ has at least $m$ edges. Add isolated vertices to reach $n$ vertices and delete edges until exactly $m$ remain. Neither operation increases the number of pentagons.
		By Lemmas~\ref{up:base} and~\ref{up:blowup}, and since $v_q\ge q^9$ and $q>q_*/2$,
		\[
		N_5(B_q(t))\le Cq^{17}\left(\frac n{v_q}\right)^5
		\le Cn^5q^{-28}
		\le Cn^5R^{-28/5}\exp(C\sqrt{\log R}).
		\]
		Finally, $n^5R^{-28/5}=(m/n)^5R^{-3/5}$, which gives the desired upper bound in this case.
		
		It remains to consider $100\le R<R_0$. In this range, we use the complete Latin square triple system on three classes of size $s=\lfloor n/3\rfloor$, with edges $\{(1,i),(2,j),(3,i+j)\}$ for $i,j\in\mathbb Z/s\mathbb Z$. For sufficiently large $n$, it has $s^2\ge n^2/16>m$ edges. Every ordered choice of five intersection vertices determines at most one pentagon, so it has at most $n^5/10$ pentagons. Add isolated vertices and delete edges to obtain exactly $n$ vertices and $m$ edges. As $R<R_0$ is bounded, increasing the  constant in Theorem~\ref{thm:upper} makes its right-hand side at least $n^5/10$. This completes the proof.
	\end{proof}

	\appendix
\section{Proof of the finite partition lemma}\label{app:partition}

Fix $\eta\in(0,1)$ and a sequence satisfying the assumptions of
Lemma~\ref{lem:partition}. We omit the index $j$ and let $V$ denote the
vertex set of the current graph. All averages and norms use the uniform
measure on $V$ or its product on $V^2$. Every bound on the number of
parts below is independent of $j$.
For a function $J$ on $V^2$ and a partition $\mathcal P$ of $V$, let
$J_{\mathcal P}$ be obtained by replacing $J$ on each pair of parts by
its average there.
Let
$\|J\|_{\mathrm{cut}}=\sup_{|\phi|,|\psi|\le1}
|\mathbb E_{x,y}J(x,y)\phi(x)\psi(y)|$.

We first show that $W$ can be approximated in cut norm to any prescribed
accuracy by averaging over a partition whose number of parts is bounded
independently of $j$. Given $\delta>0$, uniform integrability gives an
$M$ such that $J=\min\{Q,M\}$ satisfies $\|Q-J\|_1<\delta/4$ for every
graph in the sequence.
The weak regularity argument~\cite{FK} gives a partition with
$\|J-J_{\mathcal P}\|_{\mathrm{cut}}\le\delta/2$ and a number of parts
bounded in terms of $M$ and $\delta$. Here is a short proof.
Start with the trivial partition. If $\|J-J_{\mathcal P}\|_{\mathrm{cut}}>\delta/2$,
there are sets $A,B\subseteq V$ such that the integral of
$J-J_{\mathcal P}$ over $A\times B$ has  value greater than
$\delta/8$. This follows by separating the positive and negative parts
of the test functions and averaging over their level sets.
Split each part according to membership in $A$ and $B$.
The increase in $\|J_{\mathcal P}\|_2^2$ is the squared $L^2$ distance
between the old and new averages. Cauchy--Schwarz shows that this increase
is greater than $\delta^2/64$. The squared norm is at most $M^2$, and each step
multiplies the number of parts by at most four. The process therefore
stops after a bounded number of steps.
Since averaging does not increase the $L^1$ norm, we obtain
$\|Q-Q_{\mathcal P}\|_{\mathrm{cut}}\le\delta$.

We now pass from $Q$ to $W$. For a function $\psi$ on $V$, let
$\psi_{\mathcal P}$ be its average on each part and write
$W\psi(x)=\mathbb E_y W(x,y)\psi(y)$.
If $|\psi|\le1$ and $r=\psi-\psi_{\mathcal P}$, then $r$ has average
zero on each part and $|r|\le2$. Since $W$ is symmetric,
\[
\|Wr\|_2^2
=\mathbb E_{x,z}Q(x,z)r(x)r(z)
=\mathbb E_{x,z}(Q-Q_{\mathcal P})(x,z)r(x)r(z)
\le4\delta.
\]
For $|\phi|,|\psi|\le1$, 
$\mathbb E_{x,y}[(W-W_{\mathcal P})(x,y)\phi(x)\psi(y)]=\mathbb E_x[\phi W(\psi-\psi_{\mathcal P})]
+\mathbb E_x[\psi_{\mathcal P}W(\phi-\phi_{\mathcal P})]$.
Cauchy--Schwarz bounds each term by $2\sqrt\delta$ in absolute value.
Thus $\|W-W_{\mathcal P}\|_{\mathrm{cut}}\le4\sqrt\delta$.
We may require $\mathcal P$ to refine any given partition with a bounded
number of parts. Taking their common refinement at most doubles the
cut norm error, because averaging does not increase the cut norm.

Next, choose an integer $\ell>12\eta^{-3}$. Starting with
$\mathcal P_0=\{V\}$, successively choose refinements
$\mathcal P_{i+1}$ such that for $0\le i<\ell$,
\[
\|W-W_{\mathcal P_{i+1}}\|_{\mathrm{cut}}\le\varepsilon_i,
\qquad \varepsilon_i=\eta^3 2^{-k_i},
\qquad k_i=|\mathcal P_i|.
\]
The numbers $k_i$ are bounded independently of $j$.
Indeed, once $k_i$ is bounded, $\varepsilon_i$ is bounded below by a
positive constant. The preceding approximation then bounds $k_{i+1}$.
Let $s_i(x,z)$ be the relative density of $S_z$ in the part $U$ of
$\mathcal P_i$ containing $x$, that is, $s_i(x,z)=|S_z\cap U|/|U|$. Since the partitions are nested,
\[
\sum_{i=0}^{\ell-1}\mathbb E_{x,z}(s_{i+1}-s_i)^2
=\mathbb E_{x,z}(s_\ell^2-s_0^2)\le1.
\]
Hence some $0\le i<\ell$ satisfies
$\mathbb E_{x,z}(s_{i+1}-s_i)^2\le\eta^3/12$.
The index $i$ may vary with the graph. The bounds on the numbers of parts
hold uniformly over its finitely many possible values. We call the parts
of $\mathcal P_i$ \emph{coarse parts} and those of $\mathcal P_{i+1}$ \emph{fine parts}.

We use these two consecutive partitions to define the sets in the lemma.
For each $z$, let $C(z)$ be the union of the coarse parts
on which $s_i(\cdot,z)\ge\eta$.
Group the vertices $z$ according to $C(z)$. For each resulting class $T$,
let $C_T$ be their common set. There are at most $2^{k_i}$ classes.
Each omitted coarse part has relative density less than $\eta$, so
$\lambda(S_z\setminus C(z))\le\eta$.
From $C_T$, delete every fine part $U\subseteq C_T$ for which more
than one third of the vertices $z\in T$ satisfy
$s_{i+1}(U,z)<\eta/2$. Let $D_T$ be the union of the fine parts retained
in $C_T$. Here $s_{i+1}(U,z)=|S_z\cap U|/|U|$.

For each deleted fine part $U$, we have $s_i\ge\eta$ on $U\times T$.
For more than one third of the vertices in $T$, we also have
$s_i-s_{i+1}>\eta/2$ there. Thus the contribution of $U\times T$ to
$\mathbb E_{x,z}(s_{i+1}-s_i)^2$ is at least
$(\eta^2/12)\lambda(U)\lambda(T)$.
The sets $U\times T$ are disjoint, so
\[
\sum_T\lambda(T)\lambda(C_T\setminus D_T)
\le\frac{12}{\eta^2}\mathbb E_{x,z}(s_{i+1}-s_i)^2\le\eta.
\]
Adding the loss outside $C(z)$ gives
$\sum_T\mathbb E_z[\mathbf1_T(z)\lambda(S_z\setminus D_T)]\le2\eta$.
Set $\tau=\eta2^{-k_i}$, and let $Z_0$ be the union of the classes
with $\lambda(T)<\tau$. Since there are at most $2^{k_i}$ classes,
$\lambda(Z_0)\le\eta$. The loss bound still holds after these classes
are removed.

It remains to bound the edge mass $\mu(D_T\times D_T)$.
Fix a remained class $T$ and two fine parts $U,U'\subseteq D_T$.
For each fine part, at most one third of the vertices
in $T$ have relative density below $\eta/2$. Therefore at least one third have
both relative densities at least $\eta/2$.
On each pair of fine parts, $W_{\mathcal P_{i+1}}$ is nonnegative and has
the same integral as $W$. Averaging over $z\in T$ gives
\[
\frac{\eta^2}{12}\mu(D_T\times D_T)
\le \mathbb E_{z\in T}\mathbb E_{x,y}
[W_{\mathcal P_{i+1}}(x,y)\mathbf1_{S_z}(x)\mathbf1_{S_z}(y)]
\le \frac{\mathbb E_z[\mathbf1_T(z)\mu(S_z\times S_z)]}{\lambda(T)}
+\varepsilon_i.
\]
The last inequality uses the cut norm bound on
$W-W_{\mathcal P_{i+1}}$.
Summing over the remained classes and using $\lambda(T)\ge\tau$, we obtain
\[
\sum_T\mu(D_T\times D_T)
\le\frac{12}{\eta^2}
\left(\frac{\mathbb E_z\mu(S_z\times S_z)}{\tau}
+2^{k_i}\varepsilon_i\right)
=12\eta+o(1).
\]
Here $2^{k_i}\varepsilon_i=\eta^3$. For fixed $\eta$, the uniform bound
on $k_i$ keeps $\tau$ bounded away from zero, while the numerator tends
to zero by hypothesis.
This proves all three bounds in the lemma.
\hfill$\square$

\end{document}